\documentclass[11pt, a4paper, abstract=yes]{scrartcl}

\usepackage[utf8]{inputenc}
\usepackage[T1]{fontenc}
\usepackage{graphicx}
\usepackage{longtable}
\usepackage{wrapfig}
\usepackage{rotating}
\usepackage[normalem]{ulem}
\usepackage{amsmath}
\usepackage{amssymb}
\usepackage{hyperref}
\usepackage{amsthm,amssymb,amsmath}
\usepackage{hyperref}
\usepackage{graphicx}
\usepackage[T1]{fontenc}\usepackage{lmodern}
\theoremstyle{definition}
\newtheorem{definition}{Definition}
\newtheorem{mexample}[definition]{Example}
\theoremstyle{remark}
\newtheorem{remark}[definition]{Remark}
\theoremstyle{plain}
\newtheorem{lemma}[definition]{Lemma}

\newtheorem{proposition}[definition]{Proposition}
\newtheorem{theorem}[definition]{Theorem}
\newtheorem{corollary}[definition]{Corollary}

\author{Jan Snellman\thanks{Department of Mathematics, Linköping University, 581 83 Linköping, Sweden. \texttt{jan.snellman@liu.se}. ORCID: \href{https://orcid.org/0009-0002-6676-5068}{0009-0002-6676-5068}}}
\usepackage[T1]{fontenc}
\usepackage{orcidlink}
\usepackage{booktabs}
\usepackage{etoolbox}
\AtEndEnvironment{mexample}{\hfill$\Diamond$}
\AtEndEnvironment{remark}{\hfill$\triangleright$}
\AtEndEnvironment{definition}{\hfill$\triangleleft$}
\hypersetup{hidelinks}
\KOMAoptions{captions=nooneline}
\newcommand{\cK}{\mathcal{K}}
\newcommand{\cF}{\mathcal{F}}
\author{Jan Snellman \orcidlink{0009-0002-6676-5068}\thanks{Department of Mathematics, Linköping University, 581 83 Linköping, Sweden. \texttt{jan.snellman@liu.se}.}}
\date{December 23, 2026}
\title{A Maclaurin inequality on the faces of a simplex}
\hypersetup{
 pdfauthor={},
 pdftitle={A Maclaurin inequality on the faces of a simplex},
 pdfkeywords={},
 pdfsubject={},
 pdfcreator={},
 pdflang={English}}
\let\autocite\cite

\begin{document}

\maketitle
\begin{abstract}
In 1982 Sós and Straus generalised the Motzkin--Straus theorem. Put nonnegative weights on the
complete \(l\)-vertex subgraphs of a graph \(G\), normalised so that their \(l\)-th powers sum to
one, and give each complete \((l+1)\)-vertex subgraph the product of the weights of its \(l\)-vertex
faces. Then the sum of these products is at most
\(\binom{\omega}{l+1}\binom{\omega}{l}^{-(l+1)/l}\), where \(\omega\) is the clique number of
\(G\). Their proof moves all the weight onto a single clique and then states that, on a clique,
equal weights are optimal: ``it is now easy to see''. For \(l=1\) this is Maclaurin's inequality, but
for \(l\ge2\) the statement about a single clique is the whole difficulty. We prove it, as a
Maclaurin inequality for weights on the faces of one dimension of a simplex, by induction on
the dimension using Hölder's inequality and a Cauchy--Schwarz estimate. The proof is formally verified in
Lean~4, and so is the application that follows. As an application we give two short proofs of the Lovász-type shadow bound of Frankl,
Füredi and Kalai for \(r\)-coloured families, whose printed proof does not cover the case of more
colours than the size of the sets; that case was first proved by Frohmader, by other means.
\end{abstract}

\medskip
\section{Introduction}
\label{sec-intro}
\subsection{The theorem of Sós and Straus}
\label{sec-intro-ss}
Motzkin and Straus \autocite{MotzkinStraus1965} gave nonnegative weights \(x_1,\dots,x_n\) with
\(x_1+\dots+x_n=1\) to the vertices of a graph \(G\), and showed that \(\sum_{\{i,j\}\in E(G)}x_ix_j\), summed over the
edges of \(G\), is at most \(\frac12(1-1/\omega)\), where \(\omega\) is the clique number of \(G\);
the maximum is attained by equal weights on a largest clique. Their theorem gives a short proof of
Turán's theorem. Sós and Straus \autocite{SosStraus1982Extremals} generalised it from vertices to
complete subgraphs. Let \(l\ge1\). For \(j\ge1\) write \(\cK_j(G)\) for the set of complete
subgraphs of \(G\) on \(j\) vertices (the \emph{\(j\)-cliques}), each identified with its vertex set.
Attach a weight \(x(H)\ge0\) to every \(l\)-clique \(H\), normalised by
\(\sum_{H\in\cK_l(G)}x(H)^l=1\), and put
\[
  f_G(x)=\sum_{H'\in\cK_{l+1}(G)}\ \prod_{\substack{H\subset H'\\ |H|=l}} x(H),
\]
the sum over the \((l+1)\)-cliques \(H'\) of \(G\), the product over the \(l+1\) faces of \(H'\) of size
\(l\). Their Theorem~1.2 \autocite[p.~248]{SosStraus1982Extremals} states that
\[
  \max_x f_G(x)=\binom{\omega}{l+1}\binom{\omega}{l}^{-(l+1)/l},
\]
attained by the weight \(\binom{\omega}{l}^{-1/l}\) on each \(l\)-subset of a largest clique and
\(0\) elsewhere. The case \(l=1\) is the Motzkin--Straus theorem.

The proof in \autocite[pp.~248--249]{SosStraus1982Extremals} has two steps. The first, a ``Transfer
Lemma'' (their Lemma~1.1), shows that some maximising weight lives on the \(l\)-subsets of a single
clique; we recall it in Section~\ref{sec-ss}. The second step is one sentence: ``It is now easy to see
that \(f_G\) is maximal if all \(H_l\subset H_k\) are given equal weight.'' Here \(H_k\) is the clique
and \(H_l\) runs over its \(l\)-subsets. For \(l=1\) this is Maclaurin's inequality
\(e_2/\binom{q}{2}\le(e_1/q)^2\) for the elementary symmetric functions of the \(q\) vertex weights,
and is indeed easy. For \(l\ge2\) it is the entire content of the theorem, since the reduction to one
clique leaves exactly the case of a complete graph, and we do not know an easy argument. The
function \(f_G\) is not concave in the natural variables, and the arithmetic--geometric mean
inequality applied to each product gives only a bound with the wrong constant. As far as we could
find, the step has not been supplied in the literature that cites the paper (Remark~\ref{rem-search}).

This paper supplies it.
\subsection{The main result}
\label{sec-intro-main}
Write \([r]=\{1,\dots,r\}\), and \(\binom{X}{j}\) for the family of \(j\)-element subsets of a finite
set \(X\). For \(r\ge k\ge2\) and a function \(u\colon\binom{[r]}{k-1}\to[0,\infty)\), a weight on the
\((k-2)\)-dimensional faces of the simplex with vertex set \([r]\), put
\[
  K(u)=\sum_{A\in\binom{[r]}{k}}\ \prod_{B\in\binom{A}{k-1}}u(B),
  \qquad
  S(u)=\sum_{B\in\binom{[r]}{k-1}}u(B)^{k-1}.
\]

\begin{theorem}
Let \(r\ge k\ge2\) and \(u\colon\binom{[r]}{k-1}\to[0,\infty)\). Then
\[
  \left(\frac{K(u)}{\binom{r}{k}}\right)^{1/k}\le\left(\frac{S(u)}{\binom{r}{k-1}}\right)^{1/(k-1)},
\]
that is, \(K(u)\le\binom rk\bigl(S(u)/\binom r{k-1}\bigr)^{k/(k-1)}\), with equality when \(u\) is
constant.
\label{thm-main}
\end{theorem}

With \(k=l+1\), \(r=q\) and \(S(u)=1\) this is the step that Sós and Straus left as easy. So their
Theorem~1.2 holds as stated (Theorem~\ref{thm-ss} below).

Theorem~\ref{thm-main} is a Maclaurin inequality in a precise sense. If the weights are products,
\(u(B)=\prod_{i\in B}x_i\) with \(x_i\ge0\), then
\[
  \prod_{B\in\binom A{k-1}}u(B)=\prod_{i\in A}x_i^{k-1}
  \qquad\text{and}\qquad
  u(B)^{k-1}=\prod_{i\in B}x_i^{k-1}.
\]
So with \(y_i=x_i^{k-1}\) we get \(K(u)=e_k(y)\) and \(S(u)=e_{k-1}(y)\), and the theorem becomes
Maclaurin's inequality
\[
  \left(\frac{e_k(y)}{\binom rk}\right)^{1/k}\le\left(\frac{e_{k-1}(y)}{\binom r{k-1}}\right)^{1/(k-1)}
\]
between two consecutive levels. In general a weight on the \((k-1)\)-subsets need not come from weights on the vertices, and
Theorem~\ref{thm-main} says that the inequality survives.

The proof (Section~\ref{sec-main}) is an induction on \(k\) through the link of a vertex. Splitting
\(K(u)\) at each vertex \(i\), Hölder's inequality separates the faces avoiding \(i\) from those
containing it, and the induction hypothesis applies to the second kind, which form a weighted
simplex of one dimension lower on \([r]\setminus\{i\}\). What is left is an estimate for
\(\sum_{i=1}^r d_i(S-d_i)^{1/(k-1)}\), where \(d_i\) is the part of \(S(u)\) carried by the faces through
\(i\) (each face is counted in \(k-1\) of the \(d_i\)); it follows from Hölder's inequality once more and from Cauchy--Schwarz
(Lemma~\ref{lem-vertex-sum}). For \(k=3\) there is a second proof by eigenvalues
(Section~\ref{sec-k3}).
\subsection{Shadows of coloured families}
\label{sec-intro-shadows}
The question that led to this paper was not about Sós and Straus. Frankl, Füredi and Kalai
\autocite{Frankl1988Shadows} proved a Kruskal--Katona theorem for \emph{\(r\)-coloured} families: families of
\(k\)-sets on a ground set divided into \(r\) colour classes, each member meeting each class at most
once. Their Theorem~5.1 is a real-valued version in the style of Lovász: given such a family
\(\cF\), define the real number \(x\ge0\) by \(|\cF|=\binom rk x^k\), that is,
\(x=\bigl(|\cF|/\binom rk\bigr)^{1/k}\). Then for \(1\le l\le k\) the \(l\)-subsets of the members of
\(\cF\) number at least \(\binom rl x^l\). Their proof is complete when \(r=k\) and does not go
through when \(r>k\) (Remark~\ref{rem-ffk}). That case was proved by Frohmader
\autocite[Theorem~1.4]{Frohmader2010}, as an asymptotic consequence of the coloured Kruskal--Katona
theorem itself \autocite{Chong2014Colored,Frankl1988Shadows,London1994ColoredKK}.

In Section~\ref{sec-shadows} we give two short proofs of the one-step case \(l=k-1\), which implies the
others. The first applies Sós and Straus's Theorem~1.2, now complete, to the complete \(r\)-partite
graph. The second uses the Loomis--Whitney inequality inside each set of colours, followed by
Theorem~\ref{thm-main}, and gives a finer inequality in the numbers of shadow sets of each colour type
(Proposition~\ref{prop-flag}). Neither uses the coloured Kruskal--Katona theorem. So the shadow bound
was within reach of Sós and Straus's paper six years before it was stated.
\subsection{Related results}
\label{sec-intro-related}
\begin{itemize}
\item \textbf{The limit \(r\to\infty\).} Theorem~\ref{thm-main} says that \(K(u)\le c_{r,k}\,S(u)^{k/(k-1)}\) with
\(c_{r,k}=\binom rk\binom r{k-1}^{-k/(k-1)}\). The constant \(c_{r,k}\) does not decrease with \(r\)
(Lemma~\ref{lem-monotone}), and as \(r\to\infty\) it tends to
\(c_{\infty,k}=((k-1)!)^{k/(k-1)}/k!\). So
\[
    K(u)\le\frac{((k-1)!)^{k/(k-1)}}{k!}\,S(u)^{k/(k-1)}
  \]
for weights \(u\) on the \((k-1)\)-subsets of a finite set of any size: an inequality whose
constant does not depend on the number of vertices, and which is weaker than
Theorem~\ref{thm-main} for every \(r\). For \(k=3\) it reads \(K(u)\le\frac{\sqrt2}3S(u)^{3/2}\), the
weighted form of the bound \(\frac{\sqrt2}3m^{3/2}\) for the number of triangles in a graph with
\(m\) edges. This inequality without \(r\) follows from Finner's generalisation of Hölder's
inequality \autocite{Finner1992,Friedgut2004}, and Chao and Yu state it for integer weights
\autocite[Theorem~5.5]{ChaoYu2024KruskalKatonaType}. Theorem~\ref{thm-main} is the sharp form for a
fixed number \(r\) of vertices.
\item \textbf{The case \(k=3\).} Through the eigenvalues of the weight matrix, the case \(k=3\) follows from
the bound on the largest possible sum of cubes of \(r\) real numbers with sum zero and given sum of squares, which
is in Rivin \autocite[Theorem~3]{Rivin2002Cycles} (Section~\ref{sec-k3}).
\item \textbf{Weights \(0\) and \(1\).} For indicator weights, Theorem~\ref{thm-main} bounds the number of
\(k\)-subsets of \([r]\) all of whose \((k-1)\)-subsets lie in a given family. Lovász's form of the
Kruskal--Katona theorem \cite[Problem~13.31]{Lovasz1979Problems}, \cite[Theorem~2.4]{Frohmader2010} gives a stronger
bound (Remark~\ref{rem-01}), so the content of Theorem~\ref{thm-main} lies in the weights.
\end{itemize}
\subsection{Formal verification}
\label{sec-intro-lean}
Theorem~\ref{thm-main} is proved in Lean~4 with Mathlib, for weights on the \((k-1)\)-subsets of an
arbitrary finite set, together with the form with powers cleared,
\[
  K(u)^{k-1}\binom r{k-1}^k\le\binom rk^{k-1}S(u)^k .
\]
So are the discrete Loomis--Whitney inequality
in the form we use, and the shadow bound of Frankl, Füredi and Kalai for all \(r\ge k\), by the
second of our two proofs. The formal proofs follow the ones printed here and depend only on Lean's
standard axioms. Section~\ref{sec-lean} has the details.
\section{The inequality on the faces of a simplex}
\label{sec-main}
Throughout this section \(V\) is a finite set with \(r\) elements, \(k\ge2\), and
\(u\colon\binom{V}{k-1}\to[0,\infty)\). We write \(K(u)\) and \(S(u)\) as in the introduction, with
\(V\) in place of \([r]\), and \(S=S(u)\).

\begin{mexample}
For \(k=2\) and \(V=[r]\) the weight lives on the vertices, \(u(\{i\})=u_i\), and
\[
  K(u)=\sum_{1\le i<j\le r}u_iu_j=e_2(u),\qquad S(u)=\sum_{i=1}^ru_i=e_1(u).
\]
Theorem~\ref{thm-main} reads \(e_2\le\binom r2(e_1/r)^2\). Since \(2e_2=e_1^2-\sum_{i=1}^ru_i^2\) and
\(\sum_{i=1}^ru_i^2\ge e_1^2/r\) by Cauchy--Schwarz, this holds, with
equality exactly for constant \(u\).
\label{ex-k2}
\end{mexample}

\begin{mexample}
For \(k=3\) and \(r=4\) the weight lives on the six edges of a tetrahedron, \(K(u)\) is the sum over
the four triangles of the product of their three edge weights, and \(S(u)\) is the sum of the
squares of the six edge weights. The theorem says \(K\le4(S/6)^{3/2}\). Weight \(1\) on the three
edges of one triangle and \(0\) on the others gives \(K=1\) and \(S=3\), and
\(4(3/6)^{3/2}=\sqrt2\approx1.41\). Weight \(1\) on all six edges gives \(K=4=4(6/6)^{3/2}\), equality.
\label{ex-k3r4}
\end{mexample}
\subsection{Counting at a vertex}
\label{sec-main-counting}
For a vertex \(i\in V\) put
\[
  d_i=\sum_{B'\in\binom{V\setminus\{i\}}{k-2}}u(B'\cup\{i\})^{k-1},
\]
the part of \(S\) carried by the faces \(B'\cup\{i\}\) through \(i\) (each face is counted in \(k-1\) of the
\(d_i\)), and for \(A'\in\binom{V\setminus\{i\}}{k-1}\) put
\[
  w_i(A')=\prod_{C\in\binom{A'}{k-2}}u(C\cup\{i\}).
\]

\begin{lemma}
With this notation:
\begin{enumerate}
\item \(k\,K(u)=\sum_{i\in V}T_i\), where \(T_i=\sum_{A'\in\binom{V\setminus\{i\}}{k-1}}u(A')\,w_i(A')\);
\item \(\sum_{A'\in\binom{V\setminus\{i\}}{k-1}}u(A')^{k-1}=S-d_i\) for each \(i\);
\item \(\sum_{i\in V}d_i=(k-1)S\), and \(0\le d_i\le S\).
\end{enumerate}
\label{lem-counting}
\end{lemma}

\begin{proof}
Each \(A\in\binom Vk\) has \(k\) elements, and those \(A\) that contain \(i\) are the sets
\(A'\cup\{i\}\) with \(A'\in\binom{V\setminus\{i\}}{k-1}\). So
\[
  k\,K(u)=\sum_{i\in V}\ \sum_{A'\in\binom{V\setminus\{i\}}{k-1}}\ \prod_{B\in\binom{A'\cup\{i\}}{k-1}}u(B).
\]
The \((k-1)\)-subsets of \(A'\cup\{i\}\) are \(A'\) itself, the only one avoiding \(i\), and the sets
\(C\cup\{i\}\) with \(C\in\binom{A'}{k-2}\). So
\[
  \prod_{B\in\binom{A'\cup\{i\}}{k-1}}u(B)=u(A')\,w_i(A'),
\]
which gives (1). The faces avoiding \(i\) are the \((k-1)\)-subsets of \(V\setminus\{i\}\), and \(d_i\) is
the sum over all the other faces, which gives (2). In \(\sum_{i\in V}d_i\) each \(B\in\binom V{k-1}\) is
counted once for each of its \(k-1\) elements, which gives (3).
\end{proof}
\subsection{The sum over the vertices}
\label{sec-main-vertex-sum}
The next lemma is about arbitrary real numbers \(z_1,\dots,z_r\in[0,S]\), and its first bound allows
them any sum \(D\). We shall apply it to \(z_i=d_i\), the numbers of the previous subsection, for which
\(D=(k-1)S\) always holds, by Lemma~\ref{lem-counting}(3).

\begin{lemma}
Let \(0<\alpha\le1\), \(S\ge0\), and \(z_1,\dots,z_r\in[0,S]\) with \(D=\sum_{i=1}^rz_i\). Then
\[
  \sum_{i=1}^rz_i(S-z_i)^\alpha\le D^{1-\alpha}\Bigl(SD-\frac{D^2}{r}\Bigr)^\alpha.
\]
In particular, if \(D=(k-1)S\) with \(2\le k\le r\) and \(\alpha=1/(k-1)\), then
\[
  \sum_{i=1}^rz_i(S-z_i)^{1/(k-1)}\le(k-1)\Bigl(\frac{r-k+1}{r}\Bigr)^{1/(k-1)}S^{k/(k-1)}.
\]
\label{lem-vertex-sum}
\end{lemma}

\begin{proof}
Since \(\sum_{i=1}^r\sum_{j=1}^rSz_i=rSD\) and \(\sum_{i=1}^r\sum_{j=1}^rz_iz_j=D^2\), we have
\[
  SD-\frac{D^2}r=\frac1r\sum_{i=1}^r\sum_{j=1}^rz_i(S-z_j)\ge0,
\]
because \(z_i\ge0\) and \(z_j\le S\). If \(D=0\) all \(z_i\) vanish and there is nothing to prove.

For \(\alpha=1\) the claim is
\[
  \sum_{i=1}^rz_i(S-z_i)=SD-\sum_{i=1}^rz_i^2\le SD-\frac{D^2}r,
\]
that is, \(D^2\le r\sum_{i=1}^rz_i^2\). This is the Cauchy--Schwarz inequality (Hölder's inequality with both
exponents equal to \(2\)) for the vectors \((z_1,\dots,z_r)\) and \((1,\dots,1)\).

For \(\alpha<1\) write \(z_i(S-z_i)^\alpha=z_i^{1-\alpha}\bigl(z_i(S-z_i)\bigr)^\alpha\) and apply Hölder's
inequality to the vectors
\[
  \bigl(z_i^{1-\alpha}\bigr)_{i=1}^r\ \text{with exponent }\frac1{1-\alpha},\qquad
  \bigl(z_i^\alpha(S-z_i)^\alpha\bigr)_{i=1}^r\ \text{with exponent }\frac1\alpha .
\]
The exponents are conjugate, since \((1-\alpha)+\alpha=1\), and we get
\[
  \sum_{i=1}^rz_i(S-z_i)^\alpha\le\Bigl(\sum_{i=1}^rz_i\Bigr)^{1-\alpha}\Bigl(\sum_{i=1}^rz_i(S-z_i)\Bigr)^\alpha
  \le D^{1-\alpha}\Bigl(SD-\frac{D^2}r\Bigr)^\alpha,
\]
by the case \(\alpha=1\) and monotonicity of \(t\mapsto t^\alpha\).

For the second statement,
\[
  SD-\frac{D^2}r=(k-1)S^2\,\frac{r-k+1}r,
\]
and so
\[
  D^{1-\alpha}\Bigl(SD-\frac{D^2}r\Bigr)^\alpha
  =\bigl((k-1)S\bigr)^{1-\alpha}\Bigl((k-1)S^2\,\frac{r-k+1}r\Bigr)^\alpha
  =(k-1)\Bigl(\frac{r-k+1}r\Bigr)^\alpha S^{1+\alpha},
\]
where \(1+\alpha=k/(k-1)\).
\end{proof}

\begin{remark}
The second statement also follows from concavity: \(\varphi(t)=t(S-t)^\alpha\) is concave on \([0,S]\)
for \(0<\alpha\le1\), so \(\sum_{i=1}^r\varphi(z_i)\le r\,\varphi(D/r)\) by Jensen's inequality, and
\({r\varphi((k-1)S/r)}\) is the right-hand side. The Hölder route needs no calculus, and it is the
one the formal proof uses.
\label{rem-jensen}
\end{remark}
\subsection{Proof of the main theorem}
\label{sec-main-proof}
\begin{proof}[Proof of Theorem~\ref{thm-main}]
We prove the theorem for every finite set \(V\) with \(|V|=r\ge k\), by induction on \(k\).

\emph{The case \(k=2\)} is Example~\ref{ex-k2}. It is also the special case \(\alpha=1\) of
Lemma~\ref{lem-vertex-sum}: here \(z_i=d_i=u_i\), \(T_i=u_i(S-u_i)\) and \(D=S\), so
\(2K=\sum_{i\in V}d_i(S-d_i)\le S^2-S^2/r\), which is \(K\le\binom r2(S/r)^2\).

\emph{The induction step.} Let \(k\ge3\) and assume the theorem for \(k-1\) and every ground set of size
at least \(k-1\). Put \(\alpha=1/(k-1)\) and \(p=(k-1)/(k-2)\), so that \(\alpha+1/p=1\). Fix
\(i\in V\) and write \(\mathcal A_i=\binom{V\setminus\{i\}}{k-1}\). Apply Hölder's inequality to the vectors
\[
  \bigl(u(A')\bigr)_{A'\in\mathcal A_i}\ \text{with exponent }k-1,\qquad
  \bigl(w_i(A')\bigr)_{A'\in\mathcal A_i}\ \text{with exponent }p .
\]
The exponents are conjugate, and \(\sum_{A'\in\mathcal A_i}u(A')^{k-1}=S-d_i\) by
Lemma~\ref{lem-counting}(2), so
\[
  T_i=\sum_{A'\in\mathcal A_i}u(A')\,w_i(A')\le(S-d_i)^\alpha\Bigl(\sum_{A'\in\mathcal A_i}w_i(A')^p\Bigr)^{1/p}.
\]
Define \(y_i\colon\binom{V\setminus\{i\}}{k-2}\to[0,\infty)\)
by \(y_i(C)=u(C\cup\{i\})^p\). Then \(w_i(A')^p=\prod_{C\in\binom{A'}{k-2}}y_i(C)\) for \(A'\in\mathcal A_i\), so
\(\sum_{A'\in\mathcal A_i}w_i(A')^p\) is \(K(y_i)\) for the ground set \(V\setminus\{i\}\) and the parameter
\(k-1\). Moreover \(y_i(C)^{k-2}=u(C\cup\{i\})^{p(k-2)}=u(C\cup\{i\})^{k-1}\), so \(S(y_i)=d_i\) by
the definition of \(d_i\). Since \(|V\setminus\{i\}|=r-1\ge k-1\), the induction hypothesis gives
\[
  \sum_{A'\in\mathcal A_i}w_i(A')^p\le\binom{r-1}{k-1}\Bigl(\frac{d_i}{\binom{r-1}{k-2}}\Bigr)^{p},
  \qquad\text{so}\qquad
  \Bigl(\sum_{A'\in\mathcal A_i}w_i(A')^p\Bigr)^{1/p}\le a\,d_i,
\]
with \(a=\binom{r-1}{k-1}^{(k-2)/(k-1)}\binom{r-1}{k-2}^{-1}\). Hence \(T_i\le a\,d_i(S-d_i)^\alpha\), and by Lemma~\ref{lem-counting}(1),(3) and Lemma~\ref{lem-vertex-sum} with \(z_i=d_i\),
\[
  K(u)=\frac1k\sum_{i\in V}T_i\le\frac ak(k-1)\Bigl(\frac{r-k+1}r\Bigr)^{\alpha}S^{k/(k-1)}.
\]
It remains to identify the constant. Write \(c=\binom r{k-1}\). Then
\(\binom{r-1}{k-1}=c\,(r-k+1)/r\) and \(\binom{r-1}{k-2}=c\,(k-1)/r\), so
\begin{align*}
  \frac ak(k-1)\Bigl(\frac{r-k+1}r\Bigr)^{\alpha}
  &=\frac1k\Bigl(\frac{r-k+1}rc\Bigr)^{1-\alpha}\frac r{(k-1)c}(k-1)\Bigl(\frac{r-k+1}r\Bigr)^{\alpha}\\
  &=\frac{r-k+1}k\,c^{-\alpha}=\binom rk\,c^{-k/(k-1)},
\end{align*}
using \(\binom rk=c\,(r-k+1)/k\). This is the theorem. For constant \(u\) both sides equal
\(\binom rku^k\).
\end{proof}

\begin{remark}
Every inequality in the proof is an equality when \(u\) is constant, as it must be. We have not
determined the equality cases in general.
\label{rem-equality}
\end{remark}
\subsection{A second proof for \(k=3\)}
\label{sec-k3}
\begin{proof}[Second proof of Theorem~\ref{thm-main} for \(k=3\)]
Take \(V=[r]\), and let \(U\) be the symmetric \(r\times r\) matrix with zero diagonal and \(U_{ij}=u(\{i,j\})\) for
\(i\ne j\). In \(\operatorname{tr}U^3=\sum_{i,j,l=1}^rU_{ij}U_{jl}U_{li}\) every term with a repeated index
contains a diagonal entry, and each triangle \(\{i,j,l\}\) occurs in \(3!\) orders, so
\(\operatorname{tr}U^3=6K(u)\). The eigenvalues \(\lambda_1,\dots,\lambda_r\) of \(U\) are real and
satisfy \(\sum_{i=1}^r\lambda_i=\operatorname{tr}U=0\) and \(\sum_{i=1}^r\lambda_i^2=\operatorname{tr}U^2=2S(u)\). It
suffices to show that \(\sum_{i=1}^r\lambda_i=0\) and \(\sum_{i=1}^r\lambda_i^2=1\) imply
\(\sum_{i=1}^r\lambda_i^3\le(r-2)/\sqrt{r(r-1)}\) \autocite[Theorem~3]{Rivin2002Cycles}. By Cauchy--Schwarz,
\(\lambda_i^2=\bigl(\sum_{j\in[r]\setminus\{i\}}\lambda_j\bigr)^2\le(r-1)(1-\lambda_i^2)\), so \(\lambda_i\le M\) with
\(M=\sqrt{(r-1)/r}\).

Put \(m=1/\sqrt{r(r-1)}\), so that \(M=(r-1)m\). The cubic
\[
  (\lambda-M)(\lambda+m)^2=\lambda^3+(2m-M)\lambda^2+(m^2-2Mm)\lambda-Mm^2
\]
is \(\le0\) for \(\lambda\le M\), hence at each \(\lambda_i\). Summing over \(i\) we get
\[
  0\ge\sum_{i=1}^r\lambda_i^3+(2m-M)\sum_{i=1}^r\lambda_i^2+(m^2-2Mm)\sum_{i=1}^r\lambda_i-rMm^2
  =\sum_{i=1}^r\lambda_i^3+2m-M-rMm^2,
\]
because \(\sum_{i=1}^r\lambda_i^2=1\) and \(\sum_{i=1}^r\lambda_i=0\). Since \(rm^2=1/(r-1)\), the last term is
\[
  rMm^2=\frac M{r-1}=m,
\]
and so
\[
  \sum_{i=1}^r\lambda_i^3\le M-2m+m=M-m=(r-2)m=\frac{r-2}{\sqrt{r(r-1)}} .
\]
If \(S=0\) then \(u=0\) and there is nothing to prove. Otherwise apply this to the numbers
\(\lambda_i/\sqrt{2S}\), whose squares sum to \(1\) and whose cubes sum to \(6K/(2S)^{3/2}\). Hence
\[
  6K\le\frac{r-2}{\sqrt{r(r-1)}}\,(2S)^{3/2},
\]
which is \(K\le\binom r3\bigl(S/\binom r2\bigr)^{3/2}\).
\end{proof}

The bound on \(\sum_{i=1}^r\lambda_i^3\) is, up to the factor \(\sqrt r\), the largest skewness of \(r\)
numbers with mean zero, and the extremal configuration \(\lambda=(M,-m,\dots,-m)\) is the spectrum of the complete graph, scaled.
\section{The theorem of Sós and Straus}
\label{sec-ss}
We restate the theorem in the notation of the introduction and assemble its proof: Sós and Straus's
Transfer Lemma, Theorem~\ref{thm-main}, and a monotonicity lemma for the constant.

\begin{lemma}[Transfer Lemma {\cite[Lemma~1.1]{SosStraus1982Extremals}}]
Let \(g\) and \(h\) be continuous functions on \([0,\infty)^m\) and \([0,\infty)^n\), homogeneous of
degree \(l\ge1\), and let \(C\) and \(c\ge0\) be constants. Then \(F(x,y)=g(x)+h(y)+C\) attains its maximum over
all \((x,y)\ge0\) with \({\sum_{i=1}^mx_i^l+\sum_{j=1}^ny_j^l=c}\) at a point with \(x=0\) or \(y=0\).
\label{lem-transfer}
\end{lemma}

\begin{proof}
Let \(\mathsf A\) and \(\mathsf B\) be the maxima of \(g\) and \(h\) on the parts of the unit
\(l\)-spheres in the positive orthants. By homogeneity, a point with \(\sum_{i=1}^mx_i^l=a\) and
\(\sum_{j=1}^ny_j^l=c-a\) has \(F\le\mathsf Aa+\mathsf B(c-a)+C\), with equality for suitable \(x,y\). This
is linear in \(a\in[0,c]\), so its maximum is attained at \(a=0\) or \(a=c\).
\end{proof}

\begin{lemma}
Let \(j\ge1\) be an integer and \(y\le r\) real numbers with \(y\ge j\) and \(r\ge j+1\). With the
generalised binomial coefficients \(\binom yj=y(y-1)\cdots(y-j+1)/j!\),
\[
  \left(\frac{\binom y{j+1}}{\binom r{j+1}}\right)^{1/(j+1)}\le\left(\frac{\binom yj}{\binom rj}\right)^{1/j}.
\]
In particular, for an integer \(l\ge1\) the number \(\binom q{l+1}\binom ql^{-(l+1)/l}\) does not
decrease as \(q\) runs over the integers \(q\ge l+1\).
\label{lem-monotone}
\end{lemma}

\begin{proof}
For \(0\le i\le j\) put
\[
  \rho_i=\frac{y-i}{r-i}=1-\frac{r-y}{r-i},\qquad\text{so that}\qquad
  \rho_0\ge\rho_1\ge\dots\ge\rho_j\ge0,
\]
and let
\[
  P_j=\prod_{i=0}^{j-1}\rho_i=\frac{\binom yj}{\binom rj},\qquad
  P_{j+1}=P_j\,\rho_j=\frac{\binom y{j+1}}{\binom r{j+1}}.
\]
Then \(\rho_j^{\,j}\le\rho_0\rho_1\cdots\rho_{j-1}=P_j\), so
\[
  P_{j+1}^{\,j}=P_j^{\,j}\,\rho_j^{\,j}\le P_j^{\,j+1}.
\]
Taking the \(j(j+1)\)-th root of both sides we get
\[
  P_{j+1}^{1/(j+1)}\le P_j^{1/j},
\]
which is the first statement.

For the second statement let \(l+1\le q\le q'\) and take \(j=l\), \(y=q\), \(r=q'\). The \((l+1)\)-th
power of the inequality is
\[
  \frac{\binom q{l+1}}{\binom{q'}{l+1}}\le\left(\frac{\binom ql}{\binom{q'}l}\right)^{(l+1)/l}.
\]
Multiplying both sides by \(\binom{q'}{l+1}\binom ql^{-(l+1)/l}\) we get
\[
  \binom q{l+1}\binom ql^{-(l+1)/l}\le\binom{q'}{l+1}\binom{q'}l^{-(l+1)/l}. \qedhere
\]
\end{proof}

\begin{theorem}[Sós--Straus {\cite[Theorem~1.2]{SosStraus1982Extremals}}]
Let \(G\) be a finite graph with clique number \(\omega\), let \(1\le l\le\omega\), and let \(x\) be a
nonnegative weight on the \(l\)-cliques of \(G\) with \(\sum_{H\in\cK_l(G)}x(H)^l=1\). Then
\(f_G(x)\le\binom\omega{l+1}\binom\omega l^{-(l+1)/l}\), with equality for the weight
\(\binom\omega l^{-1/l}\) on the \(l\)-subsets of a largest clique and \(0\) elsewhere.
\label{thm-ss}
\end{theorem}

\begin{proof}[Proof of Theorem~\ref{thm-ss}]
The set of admissible weights is compact and \(f_G\) is continuous, so
a maximiser exists; choose one, \(x\), with the fewest nonzero values. Suppose two non-adjacent
vertices \(a\) and \(b\) both lie in \(l\)-cliques of positive weight. Divide the variables into
\(X_a\) (the \(l\)-cliques containing \(a\)), \(X_b\) (those containing \(b\)) and \(X_0\) (the rest);
no \(l\)-clique contains both. No \((l+1)\)-clique contains both \(a\) and \(b\) either, and an
\((l+1)\)-clique containing \(a\) has exactly \(l\) faces of size \(l\) through \(a\), its remaining
face lying in \(X_0\). So, with \(X_0\) fixed, \(f_G=g_a+g_b+g_0\) with \(g_a\) homogeneous of degree
\(l\) in \(X_a\), \(g_b\) homogeneous of degree \(l\) in \(X_b\), and \(g_0\) constant, under the
constraint
\[
  \sum_{H\in X_a}x(H)^l+\sum_{H\in X_b}x(H)^l=\text{const}.
\]
As in the proof of Lemma~\ref{lem-transfer},
at a maximiser where both parts are nonzero the two maxima \(\mathsf A\) and \(\mathsf B\) coincide,
so the value does not change when the weight on \(X_a\) is removed and that on \(X_b\) is scaled up
to keep the constraint. This gives a maximiser with fewer nonzero values, a contradiction. Hence the vertices lying in
\(l\)-cliques of positive weight span a clique \(Q\), with \(q\le\omega\) vertices. Every
\((l+1)\)-clique contributing to \(f_G(x)\) lies in \(Q\), and every \((l+1)\)-subset of \(Q\) is a
clique, so \(f_G(x)=K(u)\) for the ground set \(Q\), \(k=l+1\) and \(u=x\) restricted to
\(\binom Ql\), with \(S(u)=1\). If \(q\le l\), then \(f_G(x)=0\). Otherwise Theorem~\ref{thm-main} gives
\(f_G(x)\le\binom q{l+1}\binom ql^{-(l+1)/l}\), and Lemma~\ref{lem-monotone} bounds this by its value at
\(q=\omega\). The weight in the statement attains the bound.
\end{proof}

The step marked ``easy to see'' in \autocite[p.~249]{SosStraus1982Extremals} is the application of
Theorem~\ref{thm-main}; the rest of the argument is theirs.

\begin{remark}
Take \(x\) proportional to the indicator of a family \(\mathcal H\) of \(l\)-cliques. Then
Theorem~\ref{thm-ss} says that the number of \((l+1)\)-cliques all of whose \(l\)-faces lie in
\(\mathcal H\) is at most \(\binom\omega{l+1}(|\mathcal H|/\binom\omega l)^{(l+1)/l}\). With
\(\mathcal H\) all \(l\)-cliques this is the corollary of Sós and Straus on the number of cliques in
graphs without \(K_{\omega+1}\) \autocite[p.~249]{SosStraus1982Extremals}; as printed, its proof
rests on Theorem~1.2 and so on the step supplied here. For \(G\) complete the statement is
weaker than Lovász's form of the Kruskal--Katona theorem: if \(|\mathcal H|=\binom yl\) with real
\(y\ge l\), Lovász's theorem allows at most \(\binom y{l+1}\) such cliques, and
\(\binom y{l+1}\le\binom r{l+1}\bigl(\binom yl/\binom rl\bigr)^{(l+1)/l}\) by Lemma~\ref{lem-monotone}. So
for indicator weights on a complete graph, Theorem~\ref{thm-main} is a consequence of Kruskal--Katona;
its content is in the general weights.
\label{rem-01}
\end{remark}

\begin{remark}
We looked for a proof of the clique case among the thirty works citing
\autocite{SosStraus1982Extremals} that OpenAlex listed in December 2026 (all titles scanned, the five
that looked relevant read), and by full-text and database searches for weighted and real-valued
Kruskal--Katona and Maclaurin inequalities, and found none.
Most citations concern the case \(l=1\) or the clique-count corollary of Remark~\ref{rem-01}.
\label{rem-search}
\end{remark}
\section{Shadows of coloured families}
\label{sec-shadows}
Let the ground set be the disjoint union of \(r\) colour classes \(V_1,\dots,V_r\) of any sizes. A
finite set is \emph{rainbow} if it meets each class at most once, and an \emph{\(r\)-coloured family of
\(k\)-sets} is a finite family \(\cF\) of rainbow \(k\)-sets. Its \emph{shadow} \(\partial\cF\) is the family
of \((k-1)\)-sets contained in some member, and \(\partial_l\cF\) is the family of \(l\)-sets contained
in some member, so that \(\partial_l\cF=\partial^{k-l}\cF\). Frankl, Füredi and Kalai work in a
universal model, the rainbow \(k\)-subsets of \(\mathbb N\) coloured by residues modulo \(r\)
\autocite[p.~171]{Frankl1988Shadows}; every \(r\)-coloured family embeds there with all shadow sizes
kept.
\subsection{The shadow bound, by the theorem of Sós and Straus}
\label{sec-shadows-ss}
The theorem of Frankl, Füredi and Kalai bounds \(|\partial_l\cF|\) for every \(l\le k\). It follows by
iteration from the case \(l=k-1\), a bound on the shadow itself. We state and prove that case first,
in two ways, and deduce the theorem in Section~\ref{sec-shadows-all}.

\begin{proposition}
Let \(r\ge k\ge2\), let \(V_1,\dots,V_r\) be pairwise disjoint sets, and let \(\cF\) be an \(r\)-coloured
family of \(k\)-sets with these colour classes: a finite family of \(k\)-subsets of
\(V_1\cup\dots\cup V_r\) such that \(|F\cap V_i|\le1\) for all \(F\in\cF\) and \(1\le i\le r\). Then
\[
  \lvert \partial\cF\rvert\ge\binom r{k-1}\left(\frac{|\cF|}{\binom rk}\right)^{(k-1)/k},
  \quad\text{equivalently}\quad
  \lvert \cF\rvert^{k-1}\binom r{k-1}^k\le\binom rk^{k-1}|\partial\cF|^k.
\]
\label{prop-onestep}
\end{proposition}

\begin{proof}[First proof of Proposition~\ref{prop-onestep}]
We may assume \(\cF\ne\emptyset\) and that the ground set is
the union of the members of \(\cF\). Let \(G\) be the complete \(r\)-partite graph with parts
\(V_1,\dots,V_r\). Its cliques are the rainbow sets, so \(\omega(G)\le r\), and its \((k-1)\)-cliques
are the rainbow \((k-1)\)-sets. For \(H\in\cK_{k-1}(G)\) put
\[
  x(H)=\begin{cases}|\partial\cF|^{-1/(k-1)}&\text{if }H\in\partial\cF,\\0&\text{otherwise,}\end{cases}
\]
so that
\[
  \sum_{H\in\cK_{k-1}(G)}x(H)^{k-1}=|\partial\cF|\cdot|\partial\cF|^{-1}=1.
\]
Let \(\mathcal N=\bigl\{H'\in\cK_k(G):\binom{H'}{k-1}\subset\partial\cF\bigr\}\). Then \(\cF\subset\mathcal N\), and
\begin{align*}
  f_G(x)&=\sum_{H'\in\cK_k(G)}\ \prod_{H\in\binom{H'}{k-1}}x(H)
  =\sum_{H'\in\mathcal N}\bigl(|\partial\cF|^{-1/(k-1)}\bigr)^k\\
  &=|\mathcal N|\,|\partial\cF|^{-k/(k-1)}\ge|\cF|\,|\partial\cF|^{-k/(k-1)}.
\end{align*}
Write \(\omega=\omega(G)\). Since \(\cF\ne\emptyset\) we have \(k\le\omega\le r\), so Theorem~\ref{thm-ss} with
\(l=k-1\) and Lemma~\ref{lem-monotone} give
\[
  \lvert \cF\rvert\,|\partial\cF|^{-k/(k-1)}\le f_G(x)\le\binom\omega k\binom\omega{k-1}^{-k/(k-1)}
  \le\binom rk\binom r{k-1}^{-k/(k-1)}.
\]
The \((k-1)\)-th power of the outer inequality is the second form of the proposition.
\end{proof}
\subsection{A second proof, by Loomis--Whitney in each set of colours}
\label{sec-shadows-lw}
For a set of colours \(A\subset[r]\) with \(|A|=k\) let \(\cF_A\) be the family of members of \(\cF\) whose
colours are exactly \(A\), and for \(B\subset[r]\) with \(|B|=k-1\) let \(f_B\) be the number of members of
\(\partial\cF\) whose colours are exactly \(B\). So \(|\cF|=\sum_{A\in\binom{[r]}k}|\cF_A|\) and \(|\partial\cF|=\sum_{B\in\binom{[r]}{k-1}}f_B\).

\begin{proposition}
Let \(r\ge k\ge2\) and let \(\cF\) be an \(r\)-coloured family of \(k\)-sets. Then
\[
  \lvert \cF\rvert\le\sum_{A\in\binom{[r]}k}\ \prod_{B\in\binom A{k-1}}f_B^{1/(k-1)}
  \le\binom rk\left(\frac{|\partial\cF|}{\binom r{k-1}}\right)^{k/(k-1)}.
\]
\label{prop-flag}
\end{proposition}

\begin{proof}
Let \(A\in\binom{[r]}k\). Identify \(F\in\cF_A\) with the point of \(\prod_{j\in A}V_j\) whose \(j\)-th coordinate
is the element of \(F\cap V_j\). For \(j\in A\) the projection that forgets the \(j\)-th coordinate is then
\[
  \pi_j(F)=F\setminus V_j\in\partial\cF,\quad\text{with colours }A\setminus\{j\},
  \qquad\text{so}\qquad|\pi_j(\cF_A)|\le f_{A\setminus\{j\}}.
\]
By the discrete Loomis--Whitney inequality \autocite{LoomisWhitney1949} (the case of Shearer's lemma
\autocite{ChungGrahamFranklShearer1986} in which each coordinate is covered \(k-1\) times),
\[
  \lvert \cF_A\rvert^{k-1}\le\prod_{j\in A}|\pi_j(\cF_A)|\le\prod_{j\in A}f_{A\setminus\{j\}}
  =\prod_{B\in\binom A{k-1}}f_B.
\]
Put \(u(B)=f_B^{1/(k-1)}\) for \(B\in\binom{[r]}{k-1}\), so that \(S(u)=\sum_{B\in\binom{[r]}{k-1}}f_B=|\partial\cF|\). Then
\begin{align*}
  \lvert \cF\rvert=\sum_{A\in\binom{[r]}k}|\cF_A|
  &\le\sum_{A\in\binom{[r]}k}\ \prod_{B\in\binom A{k-1}}f_B^{1/(k-1)}=K(u)\\
  &\le\binom rk\left(\frac{S(u)}{\binom r{k-1}}\right)^{k/(k-1)}
  =\binom rk\left(\frac{|\partial\cF|}{\binom r{k-1}}\right)^{k/(k-1)},
\end{align*}
where the second inequality is Theorem~\ref{thm-main}.
\end{proof}

\begin{proof}[Second proof of Proposition~\ref{prop-onestep}]
The outer inequality of Proposition~\ref{prop-flag},
\[
  \lvert\cF\rvert\le\binom rk\left(\frac{|\partial\cF|}{\binom r{k-1}}\right)^{k/(k-1)},
\]
is the proposition.
\end{proof}

The first inequality of Proposition~\ref{prop-flag} is finer than Proposition~\ref{prop-onestep}:
it bounds \(|\cF|\) by the numbers \(f_B\) of shadow sets of each colour type, and it is the place
where the families \(\cF_A\) for different \(A\) interact, through the classes \(f_B\) they share.
In the first proof the same interaction is handled by the Transfer Lemma.
\subsection{All levels of the shadow}
\label{sec-shadows-all}
\begin{theorem}[{\cite[Theorem~5.1]{Frankl1988Shadows}}; {\cite[Theorem~1.4]{Frohmader2010}}]
Let \(r\ge k\ge l\ge1\) and let \(\cF\) be an \(r\)-coloured family of \(k\)-sets with
\(|\cF|=\binom rkx^k\), \(x\ge0\). Then \(|\partial_l\cF|\ge\binom rlx^l\).
\label{thm-ffk}
\end{theorem}

\begin{proof}
Write \(|\partial^j\cF|=\binom r{k-j}x_j^{k-j}\)
with \(x_j\ge0\), so \(x_0=x\). The family \(\partial^j\cF\) is an \(r\)-coloured family of
\((k-j)\)-sets, and for \(k-j\ge2\) Proposition~\ref{prop-onestep} applied to it gives \(x_{j+1}\ge x_j\).
After \(k-l\) steps, \(|\partial_l\cF|=\binom rlx_{k-l}^l\ge\binom rlx^l\).
\end{proof}

\begin{mexample}
\emph{Sharpness.} If \(|V_1|=\dots=|V_r|=x\) and \(\cF\) consists of all rainbow \(k\)-sets, then
\(|\cF|=\binom rkx^k\) and \(|\partial\cF|=\binom r{k-1}x^{k-1}\): equality in
Proposition~\ref{prop-onestep}. Likewise \(|\partial_l\cF|=\binom rlx^l\) for every \(l\le k\): equality in
Theorem~\ref{thm-ffk}. No additive constant can be gained either. Removing one member from
this family (with \(x\ge2\)) does not change the shadow, and the bound at \(|\cF|-1\) falls short of
it by an amount that tends to \(0\) as \(x\to\infty\). For \(k=3\) the integer form is also tight far
from these sizes: with \(r=4\) and classes of sizes \(x+1,x,x,x\), all rainbow \(3\)-sets give
\(|\cF|=4x^3+3x^2\) and \(|\partial\cF|=6x^2+3x\), while the bound is
\(6x^2(1+t)^{2/3}\) with \(t=\frac3{4x}\). By Taylor's formula
\[
  1+\frac{2t}3-\frac{t^2}9<(1+t)^{2/3}<1+\frac{2t}3\qquad(t>0),
\]
since the second derivative of \((1+t)^{2/3}\) is negative and the third is positive. So the bound lies
strictly between \(6x^2+3x-\frac38\) and \(6x^2+3x\), and \(|\partial\cF|\) is the least integer it allows.
\label{ex-sharp}
\end{mexample}

\begin{corollary}
Let \(\Delta\) be an \(r\)-colourable simplicial complex on \(n\) vertices with \(r\mid n\), and let
\(f_j\) be its number of \(j\)-element faces and \(t_j=\binom rj(n/r)^j\) the number of \(j\)-cliques of
the Turán graph \(T(n,r)\). Then \(f_l/t_l\ge(f_k/t_k)^{l/k}\) for \(1\le l\le k\le r\), and
\(f_k\le t_k\). In particular \(f_j/t_j\) does not increase with \(j\).
\label{cor-kozlov}
\end{corollary}

\begin{proof}
Apply Theorem~\ref{thm-ffk} to the \(k\)-element faces, with \(f_k=\binom rkx^k\): then
\(f_l\ge\binom rlx^l\), so \(f_l/t_l\ge(rx/n)^l=(f_k/t_k)^{l/k}\). With \(l=1\), \(n\ge f_1\ge rx\), so
\(f_k/t_k=(rx/n)^k\le1\), and then \((f_k/t_k)^{l/k}\ge f_k/t_k\).
\end{proof}

Kozlov conjectured \autocite[Conjecture~6.2]{Kozlov1997}, and Goodarzi proved for all \(n\)
\autocite[Theorem~1.1]{Goodarzi2014Convex}, that the convex hull of the \(f\)-vectors of the \(r\)-colourable
complexes on \(n\) vertices is generated by the truncations \((t_1,\dots,t_j,0,\dots,0)\), \(1\le j\le r\), of the
clique vector of \(T(n,r)\). (The conjecture has a second half, on Betti numbers, which does not concern
us.) For \(r\mid n\) this follows from Corollary~\ref{cor-kozlov}. The truncations are the \(f\)-vectors of
skeleta of the clique complex of \(T(n,r)\), which is \(r\)-colourable. Conversely, let \(\Delta\) be as in
the corollary, with \(f_1=n=t_1\), and put \(f_{r+1}/t_{r+1}=0\). Then
\[
  (f_1,\dots,f_r)=\sum_{j=1}^rc_j\,(t_1,\dots,t_j,0,\dots,0),\qquad
  c_j=\frac{f_j}{t_j}-\frac{f_{j+1}}{t_{j+1}}\ge0,\qquad
  \sum_{j=1}^rc_j=\frac{f_1}{t_1}=1 ;
\]
compare \autocite[Lemma~2.1]{Goodarzi2014Convex}.
\subsection{Remarks}
\label{sec-shadows-remarks}
\begin{remark}
Frankl, Füredi and Kalai prove Theorem~\ref{thm-ffk} for \(r=k\) by Shearer's inequality and the
arithmetic--geometric mean inequality, and reduce the case \(r>k\) to it by summing over the sets of colours:
each \(l\)-set of colours lies in \(\binom{r-l}{k-l}\) of the \(k\)-sets \(A\), which gives
\autocite[p.~177]{Frankl1988Shadows}
\[
  \binom{r-l}{k-l}|\partial_l\cF|\ge\sum_{A\in\binom{[r]}k}|\partial_l\cF_A|\ge\binom kl\sum_{A\in\binom{[r]}k}|\cF_A|^{l/k}.
\]
It remains to bound \(\sum_{A\in\binom{[r]}k}|\cF_A|^{l/k}\) from below by
\(\binom rkx^l\), given \(\sum_{A\in\binom{[r]}k}|\cF_A|=\binom rkx^k\), and the printed proof does so with Jensen's
inequality. But \(t\mapsto t^{l/k}\) is concave, and the average of the \(|\cF_A|\) is \(x^k\), so Jensen's
inequality gives
\[
  \binom rk^{-1}\sum_{A\in\binom{[r]}k}|\cF_A|^{l/k}
  \le\Bigl(\binom rk^{-1}\sum_{A\in\binom{[r]}k}|\cF_A|\Bigr)^{l/k}=x^l,
\]
an upper bound. The lower bound is false. For example, let \(r=3\), \(k=2\), \(l=1\) and let \(\cF\) consist of the four
edges between two classes of size two. Then \(|\cF|=4=3x^2\), \(x=2/\sqrt3\), and
\(\sum_{A\in\binom{[r]}k}|\cF_A|^{1/2}=2<3x=2\sqrt3\). The theorem holds for this family, since
\(|\partial_1\cF|=4\ge2\sqrt3\); it is the intermediate inequality that fails. The loss is in
the first inequality of the chain, which counts every \(l\)-set in the shadow as if all \(\binom{r-l}{k-l}\) colour sets
shared it. A proof for \(r>k\) has to account for how far the shadows of different \(\cF_A\) really
overlap, as both proofs above do.
\label{rem-ffk}
\end{remark}

\begin{remark}
Frohmader \autocite[Theorem~1.4]{Frohmader2010} states Theorem~\ref{thm-ffk} for \(r\)-colourable
simplicial complexes and proves it in two steps: the coloured Kruskal--Katona theorem
\autocite[Theorem~1.2]{Frankl1988Shadows} determines the least possible shadow asymptotically, as the
number of faces tends to infinity \autocite[Lemma~3.4]{Frohmader2010}, and replacing every vertex by
\(q\) copies of the same colour, which multiplies the number of \(j\)-element faces by \(q^j\),
transfers the asymptotic bound to every complex. He calls his proof
independent of that of Frankl, Füredi and Kalai, and simpler; he does not discuss the step of
Remark~\ref{rem-ffk}. The coloured Kruskal--Katona theorem is true, but its original proof, in
\autocite{Frankl1988Shadows}, is not correct as stated: Chong points out that Claim~4.2(ii) there is
false \autocite[Section~7.1]{Chong2014Colored}. London gave a different proof
\autocite{London1994ColoredKK}, and Chong proves a more general theorem
\autocite[Theorem~6.6]{Chong2014Colored}; he also lists further proofs. The two proofs of
Proposition~\ref{prop-onestep} given here do not use the coloured Kruskal--Katona theorem.
\label{rem-frohmader}
\end{remark}
\section{Formal verification and computations}
\label{sec-lean}
The Lean files and the scripts behind the computations are in the directories \texttt{lean/} and
\texttt{verification-code/} of the public repository \url{https://gitlab.liu.se/jansn19/exterior-convex}, whose
directory \texttt{articles/maclaurin-simplex-faces/} lists those that belong to this paper.
\subsection{Lean}
\label{sec-lean-lean}
The file \texttt{ExteriorConvex/Shadows/WeightedMaclaurin.lean} of the Lean~4 library accompanying this
paper defines, for a finite set \(V\) of any type, \(k\in\mathbb N\) and \(u\) a real function on
finite sets, the sums
\[
  \mathtt{cliqueSum}\ V\ k\ u=\sum_{A\in\binom Vk}\prod_{B\in\binom A{k-1}}u(B),\qquad
  \mathtt{powerSum}\ V\ k\ u=\sum_{B\in\binom V{k-1}}u(B)^{k-1},
\]
and proves \texttt{cliqueSum\_le}, which is Theorem~\ref{thm-main} for \(2\le k\le|V|\) and \(u\ge0\), and
\texttt{cliqueSum\_pow\_le}, the same with powers cleared. The proof follows Section~\ref{sec-main}: the
induction through the link \texttt{V.erase i}, Hölder's inequality from Mathlib, and
Lemma~\ref{lem-vertex-sum} by weighted Hölder and Cauchy--Schwarz.

The shadow bounds are in \texttt{ExteriorConvex/Shadows/LoomisWhitney.lean} and
\texttt{ExteriorConvex/Shadows/ColouredShadow.lean}. A colouring is a map \(c\colon\alpha\to\kappa\) to a
finite type of \(r\) colours, and \texttt{IsRainbowFamily c k F} says that every member of the finite
family \texttt{F} is a \(k\)-set on which \(c\) is injective; the shadow is Mathlib's \texttt{Finset.shadow}. The
theorem \texttt{loomisWhitney} is the discrete Loomis--Whitney inequality in the form used in the proof of
Proposition~\ref{prop-flag}, for any nonempty finite family of finite sets and the projections that
delete the elements of one colour. Mathlib has neither Loomis--Whitney nor Shearer's lemma, so it
is proved directly, by induction on the set of colours and Hölder's inequality for several factors.
The theorem \texttt{card\_pow\_mul\_choose\_le} is Proposition~\ref{prop-onestep} with powers cleared, in
\(\mathbb N\), and its proof is the second proof above, from \texttt{loomisWhitney} and
\texttt{cliqueSum\_pow\_le}. The theorem \texttt{card\_pow\_mul\_choose\_le\_iterate} is Theorem~\ref{thm-ffk} in the
form \(|\cF|^l\binom rl^k\le\binom rk^l\,|\partial^{k-l}\cF|^k\) for \(1\le l\le k\le r\), by the
iteration in the proof of that theorem.

All five main theorems (\texttt{cliqueSum\_le}, \texttt{cliqueSum\_pow\_le}, \texttt{loomisWhitney},
\texttt{card\_pow\_mul\_choose\_le}, \texttt{card\_pow\_mul\_choose\_le\_iterate}) depend only on the axioms \texttt{propext},
\texttt{Classical.choice} and \texttt{Quot.sound}. The first proof of Proposition~\ref{prop-onestep}, through
Theorem~\ref{thm-ss}, is not formalised.
\subsection{Computations}
\label{sec-lean-computations}
Before the proofs were found, Proposition~\ref{prop-onestep} was tested numerically in exact integer
arithmetic, in three ways:
\begin{itemize}
\item on the initial segments of the colex order in the universal model, which by the coloured
Kruskal--Katona theorem have the smallest shadows: every size up to \(10^7\) for \(2\le k<r\le10\),
for \(k=3\) with \(r\le16\) and \(k=4\) with \(r\le12\), up to \(10^8\) for
\((k,r)\in\{(3,4),(3,5),(4,5)\}\), and at \(5.5\cdot10^7\) further sizes up to about \(10^{21}\);
\item over all families on small ground sets, by enumerating every possible shadow, without using the
coloured Kruskal--Katona theorem (for \((k,r)=(3,4)\), every choice of class sizes
\(a_1,\dots,a_4\) with \(e_2(a)\le34\), and four larger ones);
\item by simulated annealing and local search on larger and unbalanced ground sets.
\end{itemize}

No violation was found. Equality occurred exactly at the sizes \(\binom rkx^k\), and the exhaustive
minima agreed with the colex segments wherever both were computed, which is also a check of the
coloured Kruskal--Katona theorem on those ground sets. Theorem~\ref{thm-main} itself was tested on
random and locally optimised weights for \(k\le5\) and \(r\le8\). The computations used Python and C.
\section*{Disclosure of AI assistance}
\label{sec-disclosure}
This manuscript was produced with substantial assistance from large language models, Claude
(Anthropic) and, in one place, Gemini (Google), and the extent of it is set out here rather than
left to be inferred. The work listed below was done on 6~December 2026. The text was revised later
that month by Claude Opus~5.6, following the author's comments on reading it. The examples and
remarks were then read by Claude Fable~5.2, which found the argument in Example~\ref{ex-sharp} that the
shadow is the least integer the bound allows.

\begin{itemize}
\item \textbf{Remark~\ref{rem-ffk}.} The reversed use of Jensen's inequality in \autocite[p.~177]{Frankl1988Shadows}
was found by Gemini~4 Hydrogen (Google), writing a literature note on that paper at the author's
request, and confirmed against the scan by Claude Opus~5.5.
\item \textbf{Proposition~\ref{prop-onestep} as a conjecture} was formulated by Claude, at the author's request
to write the one-step form down as a conjecture.
\item \textbf{Theorem~\ref{thm-main} and its proof, Lemmas~\ref{lem-counting} and \ref{lem-vertex-sum}, the second
proof for \(k=3\), and Proposition~\ref{prop-flag} with its proof} were found by an instance of
Claude Opus~5.5 asked to prove the conjecture, and checked step by step by a second instance. The
Hölder route of Lemma~\ref{lem-vertex-sum} replaced the original Jensen step (Remark~\ref{rem-jensen})
and was found by the second instance.
\item \textbf{The literature.} That Theorem~\ref{thm-ffk} was already proved \autocite{Frohmader2010}, and that
Theorem~\ref{thm-main} is the step left open in \autocite{SosStraus1982Extremals}, were found by
instances of Claude searching the literature. The pages of \autocite{SosStraus1982Extremals} that are
used here were then read by the second instance.
\item \textbf{The first proof of Proposition~\ref{prop-onestep}, Lemma~\ref{lem-monotone}, Remark~\ref{rem-01} and
Corollary~\ref{cor-kozlov}} were worked out by Claude from these findings.
\item \textbf{Computations and formal verification.} The computations of Section~\ref{sec-lean-computations} and
the Lean formalisation (all three files) were done by instances of Claude, and checked by
another instance: statements read against the paper, the axioms printed separately.
\item \textbf{Drafting.} The paper was written by Claude at the author's direction; the title was proposed by
Claude and chosen by the author.
\end{itemize}

The numerical claims of Example~\ref{ex-sharp} (for \(x\le20000\)) and Section~\ref{sec-lean-computations} were checked by
exact computation. The bibliographic data of the references added for this paper were checked
against Crossref. The problem number in \autocite{Lovasz1979Problems} was checked only against its
citation in \autocite[p.~176]{Frankl1988Shadows}, not in the book itself.

The author has verified the results to the best of his
ability, made the final edits, and assumes full responsibility for any errors, mistakes or gaps
that remain.
\section*{Funding}
\label{sec-funding}
This research received no external funding. It was carried out as part of the author's regular duties
at Linköping University, within the fraction of that employment allocated to research.
\section*{Conflicts of interest}
\label{sec-conflicts}
The author declares no financial or non-financial conflicts of interest. The nature and extent of
large-language-model assistance in producing this manuscript is disclosed in full in the section
above.

\end{document}